\documentclass[reqno,12pt]{amsart}
\usepackage{amssymb}
\usepackage{amsmath}
\usepackage{amsthm}
\usepackage{mathrsfs}
\usepackage{mathtools}
\usepackage{enumitem}
\usepackage{xcolor}
\usepackage[colorlinks=true,linkcolor=blue,citecolor=blue,urlcolor=blue]{hyperref}

\newtheorem{theorem}{Theorem}[section]
\newtheorem{lemma}[theorem]{Lemma}
\newtheorem{proposition}[theorem]{Proposition}
\newtheorem{corollary}[theorem]{Corollary}
\theoremstyle{remark}
\newtheorem{remark}[theorem]{Remark}

\newcommand{\Rz}{\mathbb{R}}
\newcommand{\eps}{\varepsilon}
\renewcommand{\d}{{\mathrm d}}
\newcommand{\dt}{{\mathrm d} t}

\newcommand{\cof}{{\rm cof}\,}
\newcommand{\GL}{{\rm GL}_+(3)}
\newcommand{\Cad}{\mathcal{C}}
\newcommand{\CN}{\mathcal{C}_{\rm CN}}
\newcommand{\Hspace}{\mathcal{H}}
\newcommand{\Tspace}{\mathcal{T}}
\newcommand{\Ob}{\overline{\Omega}}
\newcommand{\inte}{{\rm int}\,}
\newcommand{\UUU}{\color{black}}
\newcommand{\EEE}{\color{black}}
\newcommand{\MMM}{\color{black}}
\numberwithin{equation}{section}

\begin{document}
\title[ \UUU Global variational \EEE approach to elastodynamics]
{A global variational approach to elastodynamics}

\author{Martin Kru\v{z}\'{i}k}
\address[Martin Kru\v{z}\'{i}k]{Czech Academy of Sciences, Institute of Information Theory and Automation, Pod vod\'{a}renskou v\v{e}\v{z}\'i 4,
	CZ-182 00 Praha 8, Czechia \&  Faculty of Civil Engineering, Czech Technical University, Th\'{a}kurova 7, CZ-166 29 Praha 6, Czechia.}
\email{kruzik@utia.cas.cz}
\urladdr{http://staff.utia.cas.cz/kruzik/}

\author{Ulisse Stefanelli}
\address[Ulisse Stefanelli]{Faculty of Mathematics,  University of Vienna, Oskar-Morgenstern-Platz 1, A-1090 Vienna, Austria.}
\email{ulisse.stefanelli@univie.ac.at}
\urladdr{http://www.mat.univie.ac.at/$\sim$stefanelli}

\author{Riccardo Voso}
\address[Riccardo Voso]{Czech Academy of Sciences, Institute of Information Theory and Automation, Pod vod\'{a}renskou v\v{e}\v{z}\'i 4,
	CZ-182 00 Praha 8, Czechia}
\email{voso@utia.cas.cz}
\urladdr{https://sites.google.com/view/riccardo-voso-website/}



\begin{abstract}
We investigate the application of the Weighted-Inertia-Dissipation-Energy (WIDE) variational approach to the dynamics of hyperelastic nonsimple materials. A family of parameter-dependent functionals defined over entire trajectories is introduced and proved to admit minimizers. \UUU In the small-parameter limit, we  prove that these minimizers converge \EEE up to subsequences to solutions of the elastodynamic problem. A key step \UUU in the argument is the proof of a uniform \EEE lower bound on the Jacobian of minimizers. We then show that the \UUU WIDE \EEE approach is compatible with pointwise-in-time constraints. \UUU This allows to specialize the convergence result to homeomorphic deformations. \EEE 
\end{abstract}

\maketitle

\section{Introduction}

We investigate a variational approach to the dynamics of hyperelastic nonsimple materials, modeled by the following problem \cite{martin}
\begin{align}
&y_{tt}-\nabla\cdot{\rm D}W(\nabla y)+\delta\Delta^4 y=0\quad\text{in}\ \Rz_+\times\Omega,\label{dynamicsHyperelastic}\\
&y(0,\cdot)=y^0,\quad y_t(0,\cdot)=y^1\quad\text{in}\ \Omega.\label{dynamicsHyperelastic2}
\end{align}
Here, $y=y(t,x):\Rz_+\times\Omega\to\Rz^3$ is the {\it deformation} of the hyperelastic body from its {\it reference configuration} $\Omega\subset\Rz^3$, and we consider times $t\in\Rz_+:=(0,\infty)$. The symbols $y_t$ and $\nabla y$ denote the partial time derivative and the spatial gradient, respectively, and $y^0,\,y^1:\Omega\to\Rz^3$ are given initial data. The {\it hyperelastic energy density} $W:\Rz^{3\times3}\to[0,\infty]$ is taken to be the sum of a $C^1$ function and of a singular term in the determinant of the argument, so that $W(F)\to\infty$ as $\det F\to0^+$, and ${\rm D}W$ denotes the gradient of $W$. The $\delta$-term in \eqref{dynamicsHyperelastic} corresponds to a {\it nonsimple-material} contribution and the parameter $\delta>0$ models the length scale at which nonsimple effects are not negligible. The referential mass density of the body is assumed to be constant and normalized to $1$. \UUU Finally, \EEE no external forces and natural variational boundary conditions are considered, for the sake of simplicity.

In this paper, the {\it elastodynamic problem} \eqref{dynamicsHyperelastic}--\eqref{dynamicsHyperelastic2} is tackled via the {\it Weighted-Inertia-Dissipation-Energy (WIDE)} variational approach. This hinges on the minimization of the global parameter-dependent {\it WIDE functionals} $G_\eps$ given, for $\eps>0$, by
\begin{equation*}
G_\eps(y):=
\begin{cases}
\displaystyle\int_0^\infty\!\!\int_\Omega e^{-t/\eps}\left(\frac{\eps^2}{2}|y_{tt}|^2+W(\nabla y)+\frac{\delta}{2}|\nabla^4y|^2\right)\d x\,\dt&\text{if}\ y\in K(y^0,y^1),\\[3mm]
\infty&\text{else},
\end{cases}
\end{equation*}
where $K(y^0,y^1)$ is the set of trajectories $y$ in the weighted space
\begin{equation*}
\Hspace:=H^2(\Rz_+,e^{-t/\eps}\dt;L^2(\Omega))\cap L^2(\Rz_+,e^{-t/\eps}\dt;H^4(\Omega))
\end{equation*}
with $\det\nabla y>0$ almost everywhere, $y(0,\cdot)=y^0$, and $y_t(0,\cdot)=y^1$, see Section~\ref{assumption} and $\nabla^4 = \nabla\otimes\nabla\otimes\nabla\otimes\nabla$. Here, the initial deformation $y^0\in H^4(\Omega)$ is such that $\min_{\Ob}\det\nabla y^0>0$ and the initial velocity $y^1$ is taken to be in $H^4(\Omega)$, as well.

The WIDE approach consists in minimizing $G_\eps$ and in proving that the minimizers converge (up to subsequences) to a solution of the elastodynamic problem \eqref{dynamicsHyperelastic}--\eqref{dynamicsHyperelastic2} as $\eps\to0$. This delivers a global variational approximation procedure for \eqref{dynamicsHyperelastic}--\eqref{dynamicsHyperelastic2}, paving the way for the application of general optimization techniques and of the methods of the calculus of variations. The WIDE approach is rather general and flexible. To date, it has been applied to a variety of nonlinear parabolic and hyperbolic evolution problems. The reader is referred to \cite{Stefanelli24} for a survey on theory and applications.

The relation between the elastodynamic problem and the minimization of the WIDE functionals $G_\eps$ is revealed by computing the corresponding Euler--Lagrange equation, which reads
\begin{equation}\label{eq:EL-intro}
\eps^2y^\eps_{tttt}-2\eps y^\eps_{ttt}+y^\eps_{tt}-\nabla\cdot{\rm D}W(\nabla y^\eps)+\delta\Delta^4 y^\eps=0\quad\text{in}\ \Rz_+\times\Omega.
\end{equation}
In particular, a minimizer $y^\eps$ of the WIDE functional $G_\eps$ solves, in a weak sense, the {\it elliptic-in-time regularization} \eqref{eq:EL-intro} of \eqref{dynamicsHyperelastic}, thus showing enhanced regularity in time. By taking $\eps\to0$ above, one formally recovers equation \eqref{dynamicsHyperelastic}. Note that, for all $\eps>0$, the above regularization is not {\it causal}, i.e., the state $y^\eps(t,\cdot)$ at time $t>0$ depends on the values $y^\eps(s,\cdot)$ for $s>t$. Causality is however recovered as $\eps\to0$, which is usually referred to as {\it causal limit}.

The first aim of this paper is to rigorously check the viability of the WIDE approach for the elastodynamic problem: in Theorem~\ref{WEDapproach} we prove the existence of minimizers of the WIDE functionals and their convergence, up to subsequences, to a weak solution of \eqref{dynamicsHyperelastic}--\eqref{dynamicsHyperelastic2} as $\eps\to0$. \UUU In addition to its mechanical relevance, our work  has been motivated by the remark \cite[Oss.~1, Sez.~4]{DeGiorgi} where De Giorgi proposed to extend the investigation of the WIDE approach from semilinear waves to other hyperbolic problems. Our analysis brings to an extension of the \EEE theory by Serra \& Tilli \cite{serratilli1,Serra16} to the \UUU singular-energy case of hyperelasticity. In fact, the \EEE available theory cannot be directly applied, as the energy density $W$ is singular \UUU for $\det \nabla y \to 0$. \EEE The crucial point is hence to prove \UUU a positive lower bound on  the {\it Jacobian} $\det \nabla y $ for minimizers, valid \EEE  locally in time and uniformly with respect to $\eps$. To this aim, we combine the a priori estimates of \cite{serratilli1} with the lower bound on the determinant by Healey and Kr\"omer \cite{healeyKromer}, applied on the space-time domain $[0,T]\times \bar{\Omega}$, see Lemma~\ref{lem:detunif}.

The second focus of the paper is on {\it constraints}. The positivity of the Jacobian guarantees that deformations are locally invertible, but does \UUU not imply injectivity, i.e., the non-interpenetration \EEE of matter. \UUU This \EEE  is usually enforced by additional conditions, among which the Ciarlet--Ne\v{c}as \UUU inequality \EEE
\begin{equation}\label{eq:CN-intro}
\int_\Omega\det\nabla y(t,x)\,\d x\leq|y(t,\Omega)|
\end{equation}
plays a prominent role \cite{CiarletNecas87}, see also \cite{Ball81}. For deformations \UUU $ y $ \EEE with positive Jacobian $\det \nabla y$, \EEE \eqref{eq:CN-intro} is equivalent to injectivity almost everywhere, and \UUU it \EEE is preserved under the convergences typically used in the calculus of variations. In the context of second-gradient (nonsimple) materials, injectivity and self-contact have been studied in \cite{healeyKromer,PalmerHealey17,KromerValdman19}. \UUU Inequality \EEE \eqref{eq:CN-intro} is neither convex nor open, and deformations satisfying it may experience self-contact on the boundary. At self-contact, the Euler--Lagrange equations involve contact forces, see \cite{PalmerHealey17} in the static case and \cite{CesikGravinaKampschulte24,BeKaSchw24} for dynamic situations.

We show that the WIDE approach is compatible with general closed pointwise-in-time constraints of the form $y(t,\cdot)\in\Cad$ for all $t\geq0$, where $\Cad$ is a closed subset of $C^1(\Ob)$. In Theorem~\ref{thm:constraint}, we prove that minimizers exist, that they satisfy the Euler--Lagrange equation \eqref{eq:EL-intro} in a weak sense up to the first time at which the constraint becomes active, and that, in the causal limit, they converge to trajectories which satisfy the constraint at all times and solve \eqref{dynamicsHyperelastic}--\eqref{dynamicsHyperelastic2} up to the first time at which the constraint becomes active. \UUU We apply this to the case of constraints related to the non-interpenetration of matter. In particular, we restrict the evolution to the closure of the set of injective deformations, as well as to the set of deformations satisfying \eqref{eq:CN-intro}. This allows us to identify settings in which deformations $y(t,\cdot)$ are homeomorphisms on $\Omega$ for all $t \geq 0$ and \EEE solve the elastodynamic problem up to the first self-contact, see Corollary~\ref{cor:CN}.

\MMM To the best of our knowledge, this is the first instance in which the variational approach to nonlinear waves conjectured by De Giorgi \cite{DeGiorgi} and proved by Serra \& Tilli \cite{serratilli1} is extended to large-strain elastodynamics, where the stored energy density blows up as $\det\nabla y\to0^+$ and deformations are required to be orientation preserving. The uniform lower bound on the Jacobian of Lemma~\ref{lem:detunif} keeps all approximating trajectories $y^\eps$, as well as their causal limits, orientation preserving and, under the constraints of Corollary~\ref{cor:CN}, makes them homeomorphisms of $\Omega$ at all times, so that the variational approximation respects the non-interpenetration of matter. \EEE

Alternative variational formulations of the dynamics of solids have been developed, especially within the frameworks of elasticity and viscoelasticity. Let us mention, e.g., \cite{Demoulini00,FrieseckeDolzmann97} for viscoelasticity and \cite{ivan,Demoulini01,BeKaSchw24} for elastodynamics and, more generally, hyperbolic evolutions. {\UUU The combination of the causal limit $\eps\to0$, the linearization limit for small deformations, and  the simple-material limit $\delta\to0$ will be addressed in a forthcoming paper.}

The paper is organized as follows. In Section~\ref{assumption}, we state our main result, Theorem~\ref{WEDapproach}. Section~\ref{section2} collects some preliminary material on the functional setting. Section~\ref{section4} is devoted to the proof of Theorem~\ref{WEDapproach}. In Section~\ref{sec:constraint}, we extend the analysis to closed pointwise-in-time constraints, see Theorem~\ref{thm:constraint}, by indicating the modifications needed in the proof of Theorem~\ref{WEDapproach}. Eventually, the \UUU injectivity constraint \EEE is discussed in Section~\ref{sec:CN}, see Corollary~\ref{cor:CN}.

\section{Assumptions and main results}\label{assumption}

In this section, we introduce our assumptions and state our main result, Theorem~\ref{WEDapproach}.

We let $\GL:=\{F\in\Rz^{3\times3}\,:\,\det F>0\}$ and we denote by $\cof F$ the cofactor matrix of $F\in\Rz^{3\times3}$. From now on, $\Omega$ is assumed to be a nonempty, open, bounded set in $\Rz^3$ with $C^1$ boundary. \UUU For the sake of notational simplicity, we omit the target space in the notation of function spaces and write, e.g., $L^2(\Omega)$, $H^4(\Omega)$, and $C^1(\Ob)$ instead of $L^2(\Omega;\Rz^{\UUU n})$, $H^4(\Omega;\Rz^{\UUU n})$, and $C^1(\Ob;\Rz^{\UUU n})$, respectively, the target space being clear from the context. \EEE We pose the following assumptions:
\begin{itemize}
\item[\textbf{(A0)}] $y^0,\,y^1\in H^4(\Omega)$ with $\min_{\Ob}\det\nabla y^0=:\alpha>0$.
\item[\textbf{(A1)}] The stored elastic energy density $W:\Rz^{3\times3}\to[0,\infty]$ is given by
\begin{equation*}
W(F)=
\begin{cases}
H(F)+\mu(\det F)^{-s}&\text{if}\ F\in\GL,\\
\infty&\text{else},
\end{cases}
\end{equation*}
with $\mu>0$ and $s>24$.  \UUU Here, $H\in C^1(\Rz^{3\times3})$ is nonnegative.
\end{itemize}
Note that $W$ is of class $C^1$ on $\GL$, with
\begin{equation}\label{eq:DW}
{\rm D}W(F)={\rm D}H(F)-\mu s\,\frac{\cof F}{(\det F)^{s+1}}\qquad\forall F\in\GL.
\end{equation}
Natural modeling assumptions, such as the frame indifference of $W$, the convexity of $H$, or growth conditions on ${\rm D}H$, are compatible with (A1) but are not needed in the following.

For all $\eps>0$, we define the weighted space $\Hspace$ as in the Introduction and
\begin{equation*}
K(y^0,y^1):=\{y\in\Hspace\,:\,\det\nabla y>0\ \text{a.e. in}\ \Rz_+\times\Omega,\ y(0,\cdot)=y^0,\ y_t(0,\cdot)=y^1\}.
\end{equation*}
Note that $\Hspace$ and $K(y^0,y^1)$ depend on $\eps$ through the weight. We do not indicate this dependence, for the sake of notational simplicity. For all $T>0$, every $y\in\Hspace$ belongs to $C^1([0,T];L^2(\Omega))$, as $H^2(0,T;L^2(\Omega))\hookrightarrow C^1([0,T];L^2(\Omega))$, and to $C([0,T];C^1(\Ob))$, by Proposition~\ref{lipschitzembedding} below. In particular, $y(t,\cdot)\in C^1(\Ob)$ and $y_t(t,\cdot)\in L^2(\Omega)$ are defined for every $t\geq0$, and the initial conditions are meaningful.

Our  main result concerns the viability of the WIDE variational approach.

\begin{theorem}[WIDE approach]\label{WEDapproach}
Under Assumptions {\rm (A0)--(A1)}, for all $\eps>0$ the WIDE functional $G_\eps$ admits a global minimizer $y^\eps\in K(y^0,y^1)$.

Let $\eps_k\to0$ and let $y^{\eps_k}$ be minimizers of $G_{\eps_k}$. Then, there exist a not relabeled subsequence and $y$ such that, for all $T>0$,
\begin{align*}
&y^{\eps_k}\overset{*}{\rightharpoonup}y\ \text{ in }W^{1,\infty}(0,T;L^2(\Omega)),\qquad
y^{\eps_k}\rightharpoonup y\ \text{ in }L^2(0,T;H^4(\Omega)),\\
&y^{\eps_k}\to y\ \text{ in }C([0,T];C^1(\Ob)).
\end{align*}
The limit $y$ satisfies $\det\nabla y>0$ in $[0,\infty)\times\Ob$, $y_t,\,\nabla^4y\in L^\infty(\Rz_+;L^2(\Omega))$, \UUU $y_t\in C([0,\infty);(H^4(\Omega))')$, \EEE  the initial conditions $y(0,\cdot)=y^0$ and $y_t(0,\cdot)=y^1$, \UUU the latter in $(H^4(\Omega))'$, \EEE and solves \eqref{dynamicsHyperelastic} in the distributional sense, namely,
\begin{equation}\label{eq:eqweak}
\int_0^\infty\!\!\int_\Omega\Big(-y_t\cdot\varphi_t+{\rm D}W(\nabla y):\nabla\varphi+\delta\nabla^4y:\nabla^4\varphi\Big)\,\d x\,\dt=0\qquad\forall\varphi\in C^\infty_{\rm c}(\Rz_+\times\Rz^3).
\end{equation}
\end{theorem}

The WIDE approach is compatible with closed pointwise-in-time constraints, including \UUU injectivity. \EEE In order to keep the proof of Theorem~\ref{WEDapproach} as transparent as possible, constraints are treated separately: in Section~\ref{sec:constraint} we prove the corresponding result, Theorem~\ref{thm:constraint}, by indicating the modifications needed in the proof of Theorem~\ref{WEDapproach}, and in Section~\ref{sec:CN} we apply it to \UUU injectivity, \EEE see Corollary~\ref{cor:CN}.

Throughout the paper, the parameter $\delta>0$ is fixed and we denote by $c$ a generic positive constant depending only on data, including $\delta$. The value of $c$ may change from line to line. When needed, further dependencies are indicated.

\section{Preliminaries}\label{section2}

In this section, we collect some preliminary results. In Subsection~\ref{functionSpaces}, we recall a Poincar\'e-type inequality in weighted Lebesgue--Bochner spaces. Subsection~\ref{sub:interpolation} deals with an interpolation result, which entails the H\"older continuity of the gradients of the trajectories, and with the lower bound on the determinant of \cite{healeyKromer}, which is a crucial tool in the following.

\subsection{Function spaces}\label{functionSpaces}
Let $\eps>0$, $p\in[1,\infty)$, and $B$ be a Banach space. We use the weighted Lebesgue--Bochner space (see also \cite[Section 3]{AkagiMelchionnaStefanelli})
\begin{equation*}
L^p(\Rz_+,e^{-t/\eps}\dt;B)=\{y\in\mathcal{M}(\Rz_+;B)\,:\,t\mapsto|y(t)|^p_Be^{-t/\eps}\in L^1(\Rz_+)\},
\end{equation*}
where $\mathcal{M}(\Rz_+;B)$ denotes the space of strongly measurable functions with values in $B$ and $|\cdot|_B$ is the norm in $B$. The weighted Sobolev--Bochner spaces $W^{k,p}(\Rz_+,e^{-t/\eps}\dt;B)$ are defined analogously. We recall the following Poincar\'e-type inequality \cite[Lemma 2]{AkagiMelchionnaStefanelli}.

\begin{lemma}\label{poincare}
Let $\eps>0$, $p\in[1,\infty)$, and $B$ be a reflexive Banach space. There exists a constant $C=C(\eps,p)>0$ such that
\begin{equation*}
\|y\|^p_{L^p(\Rz_+,e^{-t/\eps}\dt;B)}\leq C\Big(|y(0)|^p_B+\|y_t\|^p_{L^p(\Rz_+,e^{-t/\eps}\dt;B)}\Big)\qquad\forall y\in W^{1,p}(\Rz_+,e^{-t/\eps}\dt;B).
\end{equation*}
\end{lemma}

\UUU In the following, we identify $L^2(\Omega)$ with a subspace of the dual space $(H^4(\Omega))'$ by means of $\langle v,h\rangle:=\int_\Omega v\cdot h\,\d x$. This identification hinges upon the density of $H^4(\Omega)$ into $L^2(\Omega)$. \EEE

\subsection{Interpolation results}\label{sub:interpolation} We recall the following embedding result from \cite[Prop.~3.2]{meyries}.

\begin{lemma}[Interpolation]\label{lemmainterpolation}
Let \UUU $T>0$, \EEE $p\in(1,\infty)$, and $\Omega\subset\Rz^d$, $d\geq1$, be a nonempty, bounded, open set with $C^1$ boundary. Let $k,\,r\geq0$, $\zeta\in(0,2)$, and $\beta>0$ be given. Then, for all $\theta\in[0,1]$,
\begin{equation*}
W^{k+\zeta,p}(0,T;W^{r,p}(\Omega))\cap W^{k,p}(0,T;W^{r+\beta,p}(\Omega))\hookrightarrow W^{k+\theta\zeta,p}(0,T;W^{r+(1-\theta)\beta,p}(\Omega)).
\end{equation*}
\end{lemma}\EEE

The above lemma entails the H\"older continuity of functions in $H^2(0,T;L^2(\Omega))\cap L^2(0,T;H^4(\Omega))$ and of their gradients. \UUU We have the following \EEE

\begin{proposition}[H\"older regularity]\label{lipschitzembedding}
Let \UUU $T>0$ and \EEE $\Omega$ be a nonempty, bounded, open subset of $\Rz^3$ with $C^1$ boundary. Then, for all $\gamma\in(0,1/6)$ one has that
\begin{equation*}
H^2(0,T;L^2(\Omega))\cap L^2(0,T;H^4(\Omega))\hookrightarrow C^{0,\gamma}([0,T];C^{1,\gamma}(\Ob)).
\end{equation*}
\end{proposition}

\begin{proof}
By applying Lemma~\ref{lemmainterpolation} with $k=r=0$, $\zeta=2-\nu$, $p=2$, and $\beta=4$, for $\nu\in(0,2/3)$ and $\theta\in(1/4,3/8)$, using $H^2  \subset H^{2-\nu}$, we get
\begin{equation*}
H^{2-\nu}(0,T;L^2(\Omega))\cap L^2(0,T;H^4(\Omega))\hookrightarrow H^{(2-\nu)\theta}(0,T;H^{4(1-\theta)}(\Omega)).
\end{equation*}
As $\nu\in(0,2/3)$ implies $1/(2(2-\nu))\in(1/4,3/8)$, we can choose any $\theta\in(1/(2(2-\nu)),3/8)$. By \cite[Thm.~8.2]{diNezza} (here applied componentwise) we get
\begin{equation*}
H^{(2-\nu)\theta}(0,T;H^{4(1-\theta)}(\Omega))\hookrightarrow C^{0,\gamma_1}([0,T];H^{4(1-\theta)}(\Omega)),
\end{equation*}
with $\gamma_1=\gamma_1(\theta,\nu):=(2-\nu)\theta-1/2$. Note that $\gamma_1>0$, as $\theta>1/(2(2-\nu))$.

Let us write $H^{4(1-\theta)}(\Omega)=H^{2+\eta}(\Omega)$, where $\eta=2(1-2\theta)\in(1/2,1)$. Applying \cite[Thm.~6.7]{diNezza} we get $H^{2+\eta}(\Omega)\hookrightarrow W^{2,p^*}(\Omega)$, where $p^*=6/(3-2\eta)>3$. Hence, by \cite[Thm.~8.2]{diNezza} we have that $H^{2+\eta}(\Omega)\hookrightarrow C^{1,\gamma_2}(\Ob)$, where $\gamma_2=\gamma_2(\theta):=1-3/p^*=\eta-1/2=2(1-2\theta)-1/2\in(0,1/2)$.

The proof is concluded by computing the supremum of the H\"older exponents $\min\{\gamma_1,\gamma_2\}$ in terms of $\theta\in(1/4,3/8)$ and $\nu\in(0,2/3)$. We have
\begin{equation*}
\gamma(\theta,\nu):=\min\{\gamma_1(\theta,\nu),\gamma_2(\theta)\}=
\begin{cases}
(2-\nu)\theta-\dfrac12&\text{for}\ \theta<\dfrac{2}{6-\nu},\\[3mm]
2(1-2\theta)-\dfrac12&\text{for}\ \theta\geq\dfrac{2}{6-\nu}.
\end{cases}
\end{equation*}
As $2/(6-\nu)\in(1/(2(2-\nu)),3/8)$ for all $\nu\in(0,2/3)$, taking the supremum for $\theta\in(1/4,3/8)$ and $\nu\in(0,2/3)$ we obtain
\begin{equation*}
\sup_{\theta\in(1/4,3/8),\,\nu\in(0,2/3)}\gamma(\theta,\nu)=\sup_{\nu\in(0,2/3)}\left((2-\nu)\frac{2}{6-\nu}-\frac12\right)=\frac16,
\end{equation*}
which concludes the proof, as all exponents $\gamma \in (0,1/6)$ are attainable.
\end{proof}

We will also use the following variant on the unit time interval of the above argument: for $\kappa\in(0,1/4)$, $\nu\in(0,2\kappa/(1+\kappa))$, and $\theta\in(1/(2(2-\nu)),(1+\kappa)/4]$, an interval which is nonempty as $\nu<2\kappa/(1+\kappa)$, Lemma~\ref{lemmainterpolation} and \cite[Thm.~8.2]{diNezza} give
\begin{equation}\label{eq:unitembed}
H^2(0,1;L^2(\Omega))\cap L^2(0,1;H^4(\Omega))\hookrightarrow H^{(2-\nu)\theta}(0,1;H^{4(1-\theta)}(\Omega))\hookrightarrow C([0,1];H^{3-\kappa}(\Omega)),
\end{equation}
since $(2-\nu)\theta>1/2$ and $4(1-\theta)\geq3-\kappa$.

We conclude this section by recalling \cite[Lemma 4.1, p.~868]{healeyKromer}, applied in $\Rz^4$ to the Lipschitz domain $(0,T)\times\Omega$. 

\begin{proposition}[Lower bound]\label{thHealeyKromer}
Let \UUU $T>0$, \EEE $\Omega$ be a nonempty, open, bounded set in $\Rz^3$ with Lipschitz boundary,   $\gamma\in(0,1)$, and $s>4/\gamma$. Then, for all $L,\,M>0$ there exists a constant $\tilde c=\tilde c(\Omega,T,\gamma,M,L,s)>0$ such that, for all $j\in C^{0,\gamma}([0,T]\times\Ob)$ with $j\geq0$,
\begin{equation*}
\int_0^T\!\!\int_\Omega j^{-s}\,\d x\,\dt\leq L,\quad\|j\|_{C^{0,\gamma}([0,T]\times\Ob)}\leq M\quad\Rightarrow\quad j\geq\tilde c\ \ \text{in}\ [0,T]\times\Ob.
\end{equation*}
\end{proposition}

\UUU In the following, Proposition \ref{thHealeyKromer}  will be applied to the Jacobian \EEE  $j=\det\nabla y$, \UUU see Step 3 in the proof of Lemma \ref{lem:detunif}. \EEE

\section{Proof of Theorem~\ref{WEDapproach}}\label{section4}

In order to prove Theorem~\ref{WEDapproach}, we follow the variational approach by \textsc{Serra \& Tilli} \cite{serratilli1}. This was originally developed for a semilinear wave equation, but is amenable to other problems, see \cite[Ex.~5, Sec.~7]{Serra16}. Still, the available theory cannot be directly applied to our setting, as the elastic energy density $W\UUU (\nabla y)$ is singular for $\det \nabla y \to 0^+$. \EEE By using Proposition~\ref{thHealeyKromer}, we prove that $\det\nabla y^\eps$ is uniformly bounded away from $0$, locally in time, so that $W$ is regular and bounded on minimizers, and the \UUU classical \EEE arguments apply.

The proof is subdivided into subsections. In Subsection~\ref{timeScaling}, we prove the existence of minimizers for $\eps>0$ fixed. A priori estimates independent of $\eps$ are proved in Subsection~\ref{priori}. These estimates do not rely on the Euler--Lagrange equation, and entail a lower bound on the Jacobian of minimizers which is uniform with respect to $\eps$, see Subsection~\ref{sub:detunif}. This lower bound is then used in Subsection~\ref{sub:EL} in order to derive the Euler--Lagrange equation. Subsection~\ref{sub:local} is devoted to a local bound on second time derivatives, which is used to recover the initial velocity. Eventually, in Subsection~\ref{passagetothelimit} we pass to the causal limit $\eps\to0$.

Throughout this section, Assumptions (A0)--(A1) hold.

\subsection{Existence of minimizers}\label{timeScaling}
Let $\eps>0$. Let us begin by checking that $K(y^0,y^1)$ is not empty. Recall that $\alpha=\min_{\Ob}\det\nabla y^0>0$ and $\nabla y^0\in H^3(\Omega)\subset C(\Ob)$. Fix $R>0$ and let $K_R:=\{F\in\Rz^{3\times3}\,:\,\min_{x\in\Ob}|F-\nabla y^0(x)|\leq R\}$. As $K_R$ is compact and $F\mapsto\det F$ is a polynomial, the map $F\mapsto\det F$ is Lipschitz continuous on $K_R$. Let $L_p$ be the corresponding Lipschitz constant. \UUU Define \EEE $\overline y(t,x)=y^0(x)+\psi(t)y^1(x)$, where $\psi\in C^\infty_{\rm c}([0,\infty))$ is chosen in such a way that $\psi(0)=0$, $\psi'(0)=1$, and
\begin{equation}\label{eq:psi}
\|\psi\|_{L^\infty(\Rz_+)}\|y^1\|_{C^1(\Ob)}<\min\{R,\alpha/(2L_p)\}.
\end{equation}
We have that $\overline y(0,\cdot)=y^0$ and $\overline y_t(0,\cdot)=y^1$. Moreover, $\nabla\overline y(t,x)\in K_R$ for all $(t,x)\in[0,\infty)\times\Ob$, so that
\begin{equation*}
\det\nabla\overline y(t,x)\geq\det\nabla y^0(x)-L_p|\psi(t)||\nabla y^1(x)|\geq\alpha-\frac\alpha2=\frac\alpha2.
\end{equation*}
This ensures that $\overline y\in K(y^0,y^1)$. As $H$ is bounded on $K_R$, we readily compute that
\begin{align}
G_\eps(\overline y)&=\int_0^\infty\!\!\int_\Omega e^{-t/\eps}\left(\frac{\eps^2}{2}|\psi''(t)y^1|^2+H(\nabla\overline y)+\mu(\det\nabla\overline y)^{-s}+\frac\delta2|\nabla^4y^0+\psi(t)\nabla^4y^1|^2\right)\d x\,\dt\nonumber\\
&\leq\int_0^\infty\!\!\int_\Omega e^{-t/\eps}\left(c\,\eps^2|y^1|^2+c+\delta\big(|\nabla^4y^0|^2+\|\psi\|^2_{L^\infty(\Rz_+)}|\nabla^4y^1|^2\big)\right)\d x\,\dt\leq c\,(1+\eps^2)\,\eps.\label{lemma2.2}
\end{align}

Let us now check the existence of minimizers of $G_\eps$ by the Direct Method. Let $(y^k)_{k\in\mathbb{N}}$ be a minimizing sequence. With no loss of generality, we can assume that $\sup_kG_\eps(y^k)\leq\hat c:=G_\eps(\overline y)$. As $W\geq0$, we have that
\begin{equation*}
\frac{\eps^2}{2}\|y^k_{tt}\|^2_{L^2(\Rz_+,e^{-t/\eps}\dt;L^2(\Omega))}+\frac\delta2\|\nabla^4y^k\|^2_{L^2(\Rz_+,e^{-t/\eps}\dt;L^2(\Omega))}\leq\hat c.
\end{equation*}
By applying Lemma~\ref{poincare} to $y^k_t$ and $y^k$, with $y^k_t(0,\cdot)=y^1$ and $y^k(0,\cdot)=y^0$, and by using $\|v\|_{H^4(\Omega)}\leq c(\|v\|_{L^2(\Omega)}+\|\nabla^4v\|_{L^2(\Omega)})$ for $v\in H^4(\Omega)$, we obtain
\begin{equation}\label{minimisationEstimate}
\|y^k\|_{H^2(\Rz_+,e^{-t/\eps}\dt;L^2(\Omega))\cap L^2(\Rz_+,e^{-t/\eps}\dt;H^4(\Omega))}\leq c_{\eps},
\end{equation}
where, here and in the rest of this subsection, $c_\eps$ denotes a constant which may additionally depend on $\eps$ and on $\hat c$. Up to a not relabeled subsequence we get
\begin{equation}\label{minimisationConvergence}
y^k\rightharpoonup y\quad\text{in}\ H^2(\Rz_+,e^{-t/\eps}\dt;L^2(\Omega))\cap L^2(\Rz_+,e^{-t/\eps}\dt;H^4(\Omega)).
\end{equation}
This readily implies that $(y^0,y^1)=(y^k(0,\cdot),y^k_t(0,\cdot))\rightharpoonup(y(0,\cdot),y_t(0,\cdot))$ in $L^2(\Omega)\times L^2(\Omega)$, so that $y(0,\cdot)=y^0$ and $y_t(0,\cdot)=y^1$.

Fix now $T>0$. Bound \eqref{minimisationEstimate} entails that $\|y^k\|_{H^2(0,T;L^2(\Omega))\cap L^2(0,T;H^4(\Omega))}\leq c_\eps e^{T/(2\eps)}$. Let $\gamma\in(0,1/6)$. Proposition~\ref{lipschitzembedding} gives
\begin{equation}\label{eq:tempbound}
\|y^k\|_{C^{0,\gamma}([0,T];C^{1,\gamma}(\Ob))}\leq c_{\eps,T}.
\end{equation}
By the Ascoli--Arzel\`a Theorem, the compactness of the embedding $C^{1,\gamma}(\Ob)\subset C^1(\Ob)$, and a diagonal extraction argument, we can assume that
\begin{equation}\label{eq:uconv}
y^k\to y\quad\text{in}\ C([0,T];C^1(\Ob))\qquad\forall T>0.
\end{equation}

To prove that $y$ is actually a minimizer, it suffices to show that $y\in K(y^0,y^1)$ and $G_\eps(y)\leq\liminf_{k\to\infty}G_\eps(y^k)$. By the lower semicontinuity of the norms and convergence \eqref{minimisationConvergence} we have
\begin{equation*}
\int_0^\infty\!\!\int_\Omega e^{-t/\eps}\left(\frac{\eps^2}{2}|y_{tt}|^2+\frac\delta2|\nabla^4y|^2\right)\d x\,\dt\leq\liminf_{k\to\infty}\int_0^\infty\!\!\int_\Omega e^{-t/\eps}\left(\frac{\eps^2}{2}|y^k_{tt}|^2+\frac\delta2|\nabla^4y^k|^2\right)\d x\,\dt.
\end{equation*}
As for the elastic term, we observe that $W:\Rz^{3\times3}\to[0,\infty]$ is lower semicontinuous, as $H$ and $F\mapsto\det F$ are continuous and the function \UUU $f(d):= d^{-s}$ for $d>0$ and $f(d):=\infty$ \EEE for $d\leq0$ is lower semicontinuous on $\Rz$. By \eqref{eq:uconv}, we have that $\nabla y^k\to\nabla y$ pointwise in $[0,\infty)\times\Ob$. Fatou's Lemma and the lower semicontinuity of $W$ hence give
\begin{equation*}
\int_0^\infty\!\!\int_\Omega e^{-t/\eps}W(\nabla y)\,\d x\,\dt\leq\liminf_{k\to\infty}\int_0^\infty\!\!\int_\Omega e^{-t/\eps}W(\nabla y^k)\,\d x\,\dt\leq\hat c.
\end{equation*}
In particular, $W(\nabla y)<\infty$ almost everywhere, namely, $\det\nabla y>0$ almost everywhere in $\Rz_+\times\Omega$. Hence, $y\in K(y^0,y^1)$ and $G_\eps(y)\leq\liminf_{k\to\infty}G_\eps(y^k)$, so that $y$ minimizes $G_\eps$. For $\eps\in(0,1]$, the positivity of the Jacobian of minimizers everywhere in $[0,\infty)\times\Ob$ will follow from Lemma~\ref{lem:detunif} below.

\subsection{A priori estimates}\label{priori}
Let $\eps\in(0,1]$ and let $y^\eps\in K(y^0,y^1)$ be a minimizer of $G_\eps$. We now derive a priori estimates independent of $\eps$ by following the argument of Serra \& Tilli \cite{serratilli1}. Although \cite{serratilli1} deals with scalar semilinear waves in $\Rz^n$, the argument carries over to the current vectorial setting on the bounded domain $\Omega$ with homogeneous \UUU variational natural \EEE boundary conditions with no essential change. Let us rescale time by setting $w(\theta,x):=y^\eps(\eps\theta,x)$. Then,
\begin{equation*}
\eps\,G_\eps(y^\eps)=\mathcal{J}_\eps(w):=\int_0^\infty e^{-\theta}\Big(\frac12\|w_{\theta\theta}(\theta,\cdot)\|^2_{L^2(\Omega)}+\eps^2\Phi(w(\theta,\cdot))\Big)\,{\rm d}\theta,\quad\Phi(v):=\int_\Omega\Big(W(\nabla v)+\frac\delta2|\nabla^4v|^2\Big)\d x,
\end{equation*}
and $w$ minimizes $\mathcal{J}_\eps$ on the set $\tilde K_\eps$ of time rescalings $v(\theta,x)=\tilde y(\eps\theta,x)$ of trajectories $\tilde y\in K(y^0,y^1)$. Equivalently, $\tilde K_\eps$ is the set of $v\in H^2(\Rz_+,e^{-\theta}{\rm d}\theta;L^2(\Omega))\cap L^2(\Rz_+,e^{-\theta}{\rm d}\theta;H^4(\Omega))$ with $\det\nabla v>0$ almost everywhere, $v(0,\cdot)=y^0$, and $v_\theta(0,\cdot)=\eps y^1$. In particular, $w\in\tilde K_\eps$, whereas $w\not\in K(y^0,y^1)$ in general. By \eqref{lemma2.2}, we have that $\mathcal{J}_\eps(w)\leq c\,\eps^2$.

The functional $\mathcal{J}_\eps$ has the same structure as the one considered in \cite[(16)]{serratilli1}, with the nonnegative and time-independent potential energy $\eps^2\Phi$ replacing the energy of the semilinear wave equation. In the proofs of the estimates of \cite[Sections 2--3 and Theorem 4.1]{serratilli1}, the minimality of $w$ is used only through the following two properties:
\begin{itemize}
\item[(a)] the bound $\mathcal{J}_\eps(w)\leq c\,\eps^2$ on the minimum value, see \cite[(27)]{serratilli1}, which is obtained by comparison with an admissible competitor, here the rescaling of $\overline y$ from Subsection~\ref{timeScaling};
\item[(b)] the stationarity of $\mathcal{J}_\eps$ with respect to inner variations of the form $w(\phi(\theta),x)$, where $\phi(\theta)=\theta-\sigma g(\theta)$, $g(\theta)=\int_0^\theta\xi(r)\,{\rm d}r$, $\xi\in C^\infty_{\rm c}(\Rz_+)$, and $|\sigma|$ is small, see \cite[Proposition 3.1 and Remark 3.2]{serratilli1}.
\end{itemize}
All further ingredients of \cite[Sections 2--3 and Theorem 4.1]{serratilli1} follow from (a), from the nonnegativity and the time independence of the potential energy, and from elementary inequalities. In particular, the vanishing of the boundary terms at $\theta=\infty$, see \cite[(22) and (35)]{serratilli1}, follows from (a) by \cite[Lemmas 2.3--2.5]{serratilli1}, and the Euler--Lagrange equation is not used. Note that, for $|\sigma|$ small, $\phi$ is an increasing bijection of $[0,\infty)$ with $\phi(\theta)=\theta$ in a neighborhood of $\theta=0$. Hence, $w\circ\phi$ has the same initial data as $w$, its Jacobian \UUU $\det \nabla w $ \EEE is positive almost everywhere, and the weighted integrability is preserved, so that $w\circ\phi\in\tilde K_\eps$. Moreover, after the change of variables $r=\phi(\theta)$, the potential term of $\mathcal{J}_\eps(w\circ\phi)$ reads $\int_0^\infty e^{-\phi^{-1}(r)}(\phi^{-1})'(r)\,\eps^2\Phi(w(r,\cdot))\,{\rm d}r$, which can be differentiated with respect to $\sigma$ with no regularity of $W$ and no positivity of $\det\nabla w$ besides the almost everywhere one. Therefore, the estimates of \cite{serratilli1} hold for $w$, and hence for $y^\eps$. Precisely, \cite[Theorem 4.1, (51)--(52)]{serratilli1} give
\begin{equation*}
\int_\theta^{\theta+1}\Phi(w(r,\cdot))\,{\rm d}r\leq c,\qquad\|w_\theta(\theta,\cdot)\|^2_{L^2(\Omega)}\leq c\,\eps^2\qquad\forall\theta\geq0.
\end{equation*}
\UUU Moreover, let
\begin{equation*}
\ell(\theta):=\frac12\|w_{\theta\theta}(\theta,\cdot)\|^2_{L^2(\Omega)}+\eps^2\Phi(w(\theta,\cdot)),\qquad\Lambda(\theta):=\int_\theta^\infty e^{-r}\ell(r)\,{\rm d}r,\qquad I(\theta):=\frac12\|w_\theta(\theta,\cdot)\|^2_{L^2(\Omega)},
\end{equation*}
and $E(\theta):=I(\theta)-I'(\theta)+e^\theta\Lambda(\theta)$, where $I'(\theta)=\int_\Omega w_\theta(\theta,x)\cdot w_{\theta\theta}(\theta,x)\,\d x$ for almost every $\theta>0$. As $2\mathcal{J}_\eps(w)=\int_0^\infty e^{-\theta}\big(\|w_{\theta\theta}\|^2_{L^2(\Omega)}+2\eps^2\Phi(w)\big)\,{\rm d}\theta$ has the form of \cite[(16)]{serratilli1}, the functions $2\ell$, $2\Lambda$, $I$, and $E$ coincide with the functions $L$, $H$, $I$, and $E$ of \cite[(19), (20), (24), and (36)]{serratilli1}, respectively. Hence, by \cite[Proposition 3.1 and Lemmas 3.3--3.4]{serratilli1}, $E$ is nonincreasing with $E'(\theta)=-2\|w_{\theta\theta}(\theta,\cdot)\|^2_{L^2(\Omega)}$, and $0\leq E\leq c\,\eps^2$. In particular, $\int_0^\infty\|w_{\theta\theta}(\theta,\cdot)\|^2_{L^2(\Omega)}\,{\rm d}\theta\leq E(0)\leq c\,\eps^2$, see \cite[Remark 3.5]{serratilli1}. \EEE By scaling back to the original time variable, by covering $[t,t+T]$ with at most $T/\eps+1$ intervals of length $\eps$, and by using $y^\eps(t,\cdot)=y^0+\int_0^ty^\eps_t(r,\cdot)\,{\rm d}r$, we obtain \UUU the estimates \EEE
\begin{align}
&\int_t^{t+T}\!\!\int_\Omega\Big(W(\nabla y^\eps(r,x))+\frac\delta2|\nabla^4y^\eps(r,x)|^2\Big)\,\d x\,{\rm d}r\leq c\,(T+\eps)\qquad\forall t,\,T\geq0,\label{51b}\\
&\int_\Omega|y^\eps_t(t,x)|^2\,\d x\leq c\qquad\forall t\geq0,\label{52b}\\
&\int_\Omega|y^\eps(t,x)|^2\,\d x\leq c\,(1+t^2)\qquad\forall t\geq0,\label{53b}\\
&\int_0^\infty\!\!\int_\Omega|y^\eps_{tt}|^2\,\d x\,\dt\leq\frac{c}{\eps}.\label{eq:yttbound}
\end{align}

\subsection{Uniform positivity of the Jacobian}\label{sub:detunif}
Estimates \eqref{51b}--\eqref{eq:yttbound} allow us to prove a lower bound on the Jacobian \UUU $ \det \nabla y^\eps $ \EEE of minimizers which is uniform with respect to $\eps$.

\begin{lemma}[Uniform positivity of the Jacobian]\label{lem:detunif}
For all $\eps\in(0,1]$, let $y^\eps\in K(y^0,y^1)$ be a minimizer of $G_\eps$, and let $\gamma\in(4/s,1/6)$ be fixed. There exist $\kappa\in(0,1/4)$, $a\in[\gamma,1/6)$, and, for all $T>0$, a constant $\hat c(T)>0$, depending on data and $T$ but not on $\eps$, such that, for all $\eps\in(0,1]$,
\begin{align}
&\sup_{t\in[0,T]}\|y^\eps(t,\cdot)\|_{H^{3-\kappa}(\Omega)}\leq\UUU \frac{1}{\hat c(T)} \EEE,\label{eq:H3kappa}\\
&\|y^\eps(t_1,\cdot)-y^\eps(t_2,\cdot)\|_{C^1(\Ob)}\leq \UUU \frac{1}{\hat c(T)} \EEE|t_1-t_2|^a\qquad\forall t_1,\,t_2\in[0,T],\label{eq:timeHoelder}\\
&\|\nabla y^\eps\|_{C^{0,\gamma}([0,T]\times\Ob)}\leq \UUU \frac{1}{\hat c(T)} \EEE,\qquad\det\nabla y^\eps\geq\hat c(T)\quad\text{in}\ [0,T]\times\Ob.\label{eq:detunif}
\end{align}
\end{lemma}

\begin{proof}
In this proof, $c$ denotes constants depending on data and $T$, but not on $\eps$. Let $\kappa\in(0,1/4)$ be fixed so small that
\begin{equation*}
a:=\frac{1/2-2\kappa}{3-\kappa}\geq\gamma.
\end{equation*}
This is possible, as $\gamma<1/6$ and $a\to1/6$ as $\kappa\to0$. Note that $a<1/6$ and $1/2-\kappa>1/4>\gamma$.

\textit{Step 1: a pointwise-in-time bound.} For $\tau\in[0,T]$, let $z(r,x):=y^\eps(\tau+\eps r,x)$ for $r\in[0,1]$. Then, $z_r=\eps\,y^\eps_t(\tau+\eps r,\cdot)$ and $z_{rr}=\eps^2y^\eps_{tt}(\tau+\eps r,\cdot)$. By \eqref{53b} with $t\leq T+1$ (recall that $\eps\leq1$), \eqref{52b}, \eqref{eq:yttbound}, and \eqref{51b} with $T=\eps$, we have
\begin{align*}
&\|z\|_{L^\infty(0,1;L^2(\Omega))}\leq c,\qquad\|z_r\|_{L^\infty(0,1;L^2(\Omega))}=\eps\|y^\eps_t\|_{L^\infty(\tau,\tau+\eps;L^2(\Omega))}\leq c,\\
&\|z_{rr}\|^2_{L^2(0,1;L^2(\Omega))}=\eps^3\int_\tau^{\tau+\eps}\|y^\eps_{tt}\|^2_{L^2(\Omega)}\,\dt\leq c\,\eps^2,\qquad\int_0^1\|\nabla^4z\|^2_{L^2(\Omega)}\,{\rm d}r=\frac1\eps\int_\tau^{\tau+\eps}\|\nabla^4y^\eps\|^2_{L^2(\Omega)}\,\dt\leq\frac{c}{\delta},
\end{align*}
so that $z$ is bounded in $H^2(0,1;L^2(\Omega))\cap L^2(0,1;H^4(\Omega))$ independently of $\eps$ and $\tau$. The embedding \eqref{eq:unitembed} on the fixed interval $(0,1)$ gives $\sup_{r\in[0,1]}\|z(r,\cdot)\|_{H^{3-\kappa}(\Omega)}\leq c$, with $c$ independent of $\eps$ and $\tau$. Evaluating at $r=0$, we get $\|y^\eps(\tau,\cdot)\|_{H^{3-\kappa}(\Omega)}=\|z(0,\cdot)\|_{H^{3-\kappa}(\Omega)}\leq c$. As $\tau\in[0,T]$ is arbitrary, \eqref{eq:H3kappa} follows.

\textit{Step 2: H\"older continuity.} As $H^{3-\kappa}(\Omega)\hookrightarrow C^{1,1/2-\kappa}(\Ob)$, see, e.g., \cite{adams}, bound \eqref{eq:H3kappa} gives $\|\nabla y^\eps(t,\cdot)\|_{C^{0,1/2-\kappa}(\Ob)}\leq c$ for all $t\in[0,T]$. Moreover, $(1-a)(3-\kappa)=5/2+\kappa$. By interpolation \cite{adams}, the embedding $H^{5/2+\kappa}(\Omega)\hookrightarrow C^1(\Ob)$, bound \eqref{eq:H3kappa}, and \eqref{52b}, for all $t_1,\,t_2\in[0,T]$ we have
\begin{equation*}
\|y^\eps(t_1,\cdot)-y^\eps(t_2,\cdot)\|_{C^1(\Ob)}\leq c\,\|y^\eps(t_1,\cdot)-y^\eps(t_2,\cdot)\|^a_{L^2(\Omega)}\|y^\eps(t_1,\cdot)-y^\eps(t_2,\cdot)\|^{1-a}_{H^{3-\kappa}(\Omega)}\leq c\,|t_1-t_2|^a,
\end{equation*}
which \UUU implies \EEE \eqref{eq:timeHoelder}.

\textit{Step 3: conclusion.} As $a\geq\gamma$, $1/2-\kappa>\gamma$, and $[0,T]\times \bar{\Omega}$ is bounded, Steps 1--2 entail the first bound in \eqref{eq:detunif}. Note that $\det \nabla y^\eps \geq 0$ as $\det \nabla y^\eps$ is positive almost everywhere and continuous. Moreover, the determinant being a polynomial, $\|\det\nabla y^\eps\|_{C^{0,\gamma}([0,T]\times\Ob)}\leq M$ for some $M$ independent of $\eps$. \UUU On the other hand, $H\geq0$ by (A1), so that $\mu(\det F)^{-s}\leq W(F)$, and \eqref{51b} gives
\begin{equation*}
\int_0^T\!\!\int_\Omega(\det\nabla y^\eps)^{-s}\,\d x\,\dt\leq\frac1\mu\int_0^T\!\!\int_\Omega W(\nabla y^\eps)\,\d x\,\dt\leq\frac{c\,(T+1)}{\mu}=:L.
\end{equation*} \EEE
As $s>4/\gamma$, Proposition~\ref{thHealeyKromer} yields the second bound in \eqref{eq:detunif}. Eventually, we can choose the same constant $\hat c(T)$ in all bounds.
\end{proof}

As $T>0$ is arbitrary, Lemma~\ref{lem:detunif} entails in particular that every minimizer $y^\eps$ of $G_\eps$ with $\eps\in(0,1]$ satisfies $\det\nabla y^\eps>0$ in $[0,\infty)\times\Ob$.

\subsection{Euler--Lagrange equation}\label{sub:EL}
We introduce the space of test functions
\begin{equation*}
\begin{aligned}
\Tspace:=\big\{\eta\in H^2_{\rm loc}([0,\infty);L^2(\Omega))\cap L^2_{\rm loc}([0,\infty);H^4(\Omega))\,:\ &\eta=0\ \text{in}\ (\Rz_+\setminus J)\times\Omega\\
&\text{for some compact}\ J\subset\Rz_+\big\}.
\end{aligned}
\end{equation*}
Note that $\Tspace\subset\Hspace$ and that every $\eta\in\Tspace$ satisfies $\eta(0,\cdot)=\eta_t(0,\cdot)=0$, as $J\subset\Rz_+=(0,\infty)$ is compact.

\begin{lemma}[Euler--Lagrange equation]\label{lem:EL}
Let $\eps\in(0,1]$ and let $y\in K(y^0,y^1)$ minimize $G_\eps$. Then,
\begin{equation}\label{55b}
\int_0^\infty\!\!\int_\Omega e^{-t/\eps}\Big(\eps^2y_{tt}\cdot\eta_{tt}+{\rm D}W(\nabla y):\nabla\eta+\delta\nabla^4y:\nabla^4\eta\Big)\,\d x\,\dt=0\qquad\forall\eta\in\Tspace.
\end{equation}
\end{lemma}

\begin{proof}
Let $\eta\in\Tspace$ and let $b>0$ be such that $\eta=0$ in $(b,\infty)\times\Omega$. By Proposition~\ref{lipschitzembedding}, we have that $\eta\in C([0,b];C^1(\Ob))$, so that $m_\eta:=\sup_{t\in[0,b]}\|\eta(t,\cdot)\|_{C^1(\Ob)}<\infty$. By Lemma~\ref{lem:detunif}, we have $|\nabla y|\leq\hat c(b)^{-1}$ and $\det\nabla y\geq\hat c(b)$ in $[0,b]\times\Ob$. As $F\mapsto\det F$ is locally Lipschitz continuous, there exists $\sigma_0>0$ such that $|\nabla y+\sigma\nabla\eta|\leq\hat c(b)^{-1}+1$ and $\det(\nabla y+\sigma\nabla\eta)\geq\hat c(b)/2$ in $[0,b]\times\Ob$ for all $|\sigma|\leq\sigma_0$.

Let $|\sigma|\leq\sigma_0$. Then, $y+\sigma\eta\in\Hspace$ with $(y+\sigma\eta)(0,\cdot)=y^0$ and $(y+\sigma\eta)_t(0,\cdot)=y^1$. Moreover, $\det\nabla(y+\sigma\eta)>0$ almost everywhere, as $\eta=0$ for $t>b$. Hence, $y+\sigma\eta\in K(y^0,y^1)$, and the function $\sigma\mapsto G_\eps(y+\sigma\eta)$ attains its minimum on $[-\sigma_0,\sigma_0]$ at $\sigma=0$. This function is differentiable at $\sigma=0$. Indeed, the inertial and the nonsimple terms are quadratic in $\sigma$. As for the elastic term, for $|\sigma|\leq\sigma_0$ the matrices $\nabla y+\sigma\nabla\eta$ take values on $[0,b]\times\Ob$ in the compact set $K_b:=\{F\in\Rz^{3\times3}\,:\,|F|\leq\hat c(b)^{-1}+1,\ \det F\geq\hat c(b)/2\}\subset\GL$, and $\nabla\eta=0$ for $t>b$. As $W$ is of class $C^1$ on $K_b$, for $0<|\sigma|\leq\sigma_0$ the difference quotients $\big(W(\nabla y+\sigma\nabla\eta)-W(\nabla y)\big)/\sigma$ converge pointwise to ${\rm D}W(\nabla y):\nabla\eta$ as $\sigma\to0$. Moreover, they are bounded by $m_\eta\max_{K_b}|{\rm D}W|$ on $[0,b]\times\Omega$ and vanish for $t>b$. The dominated convergence theorem then implies that
\begin{equation*}
\frac{\d}{\d\sigma}\int_0^\infty\!\!\int_\Omega e^{-t/\eps}W(\nabla y+\sigma\nabla\eta)\,\d x\,\dt\Big|_{\sigma=0}=\int_0^\infty\!\!\int_\Omega e^{-t/\eps}{\rm D}W(\nabla y):\nabla\eta\,\d x\,\dt.
\end{equation*}
Hence, the derivative of $\sigma\mapsto G_\eps(y+\sigma\eta)$ at $\sigma=0$ vanishes, which is \eqref{55b}.
\end{proof}

Recall that ${\rm D}W$ is given by \eqref{eq:DW}. In particular, for $\eps\in(0,1]$, every minimizer of $G_\eps$ solves the Euler--Lagrange equation \eqref{eq:EL-intro} in the weak sense of \eqref{55b}.

\subsection{A local bound on second time derivatives}\label{sub:local}
The initial velocity is recovered in the causal limit by means of the following local bound on $y^\eps_{tt}$, which only uses the Euler--Lagrange equation \eqref{55b} close to the initial time.

\begin{lemma}[Local bound on $y^\eps_{tt}$]\label{lem:local}
Let $t_0>0$. There exists $C>0$, depending on data and $t_0$ only, such that, for all $\eps\in(0,1]$ and all minimizers $y^\eps\in K(y^0,y^1)$ of $G_\eps$,
\begin{equation}\label{eq:local}
\left\|\int_\Omega y^\eps_{tt}(\cdot,x)\cdot h(x)\,\d x\right\|_{L^2(0,t_0/8)}\leq C\|h\|_{H^4(\Omega)}\qquad\forall h\in H^4(\Omega).
\end{equation}
\end{lemma}

\begin{proof}
In this proof, $c$ denotes constants depending on data and $t_0$, but not on $\eps$ and $h$. Fix $h\in H^4(\Omega)$, let $y:=y^\eps$, and set
\begin{equation*}
m(t):=\int_\Omega y_{tt}(t,x)\cdot h(x)\,\d x,\qquad f(t):=\int_\Omega\Big({\rm D}W(\nabla y(t,x)):\nabla h(x)+\delta\nabla^4y(t,x):\nabla^4h(x)\Big)\,\d x.
\end{equation*}

\textit{Step 1: bounds on $f$ and $m$.} By Lemma~\ref{lem:detunif}, $\nabla y$ takes values in the compact set $\{F\in\Rz^{3\times3}\,:\,|F|\leq\hat c(t_0)^{-1},\ \det F\geq\hat c(t_0)\}\subset\GL$ on $[0,t_0]\times\Ob$, so that $|{\rm D}W(\nabla y)|\leq c$ in $[0,t_0]\times\Ob$. Hence, $|f(t)|\leq c\,\|\nabla h\|_{L^1(\Omega)}+\delta\|\nabla^4y(t,\cdot)\|_{L^2(\Omega)}\|\nabla^4h\|_{L^2(\Omega)}$ for $t\in(0,t_0)$, and \eqref{51b} gives $\|f\|_{L^2(0,t_0)}\leq c\,\|h\|_{H^4(\Omega)}$. Moreover, \eqref{eq:yttbound} gives $\|m\|_{L^2(0,t_0)}\leq c\,\eps^{-1/2}\|h\|_{L^2(\Omega)}$.

\textit{Step 2: representation of $m$.} We follow \cite[proof of Theorem 4.2]{serratilli1}. Let $\chi\in C^\infty([0,\infty);[0,1])$ with $\chi=1$ on $[0,t_0/4]$ and $\chi=0$ on $[t_0/2,\infty)$, and let $\zeta\in C^{1,1}(\Rz)$ be defined as
	\begin{equation*}
		\zeta(t):=
		\begin{cases}
			0&\text{if}\ t\leq0,\\
			t^2&\text{if}\ t\in(0,1),\\
			2t-1&\text{if}\ t\geq1.
		\end{cases}
	\end{equation*}
	For $T\in(0,t_0/8)$ and $n\in\mathbb{N}$ with $1/n<t_0/8$, we set
	\begin{equation*}
		\zeta_n(t):=\frac1n\,\zeta\big(n(t-T)\big)=
		\begin{cases}
			0&\text{if}\ t\leq T,\\
			n(t-T)^2&\text{if}\ t\in(T,T+1/n),\\
			2(t-T)-1/n&\text{if}\ t\geq T+1/n.
		\end{cases}
\end{equation*}
The function $\eta(t,x):=\chi(t)\zeta_n(t)h(x)$ belongs to $\Tspace$, as it vanishes outside $[T,t_0/2]\times\Omega$. As $\chi=1$ on $(T,T+1/n)$ and $\zeta_n'=2$ on the support of $\chi'$, we have
\begin{equation*}
(\chi\zeta_n)''=2n\,\mathbf{1}_{(T,T+1/n)}+4\chi'+\chi''\zeta_n,
\end{equation*}
where $\mathbf{1}_{(T,T+1/n)}$ denotes the characteristic function of $(T,T+1/n)$. Hence, \eqref{55b} gives
\begin{equation*}
2n\eps^2\int_T^{T+1/n}e^{-t/\eps}m\,\dt+\eps^2\int_0^\infty e^{-t/\eps}m\,(4\chi'+\chi''\zeta_n)\,\dt+\int_0^\infty e^{-t/\eps}\chi\zeta_nf\,\dt=0.
\end{equation*}
As $0\leq\zeta_n(t)\leq2(t-T)^+$ and $\zeta_n(t)\to2(t-T)^+$ for all $t$, and $m,\,f\in L^1(0,t_0)$, we can pass to the limit as $n\to\infty$ by the Lebesgue Differentiation Theorem in the first term and by dominated convergence in the other two terms. After multiplication by $e^{T/\eps}/(2\eps^2)$, for almost every $T\in(0,t_0/8)$ we obtain
\begin{align*}
m(T)&=-\frac1{\eps^2}\int_T^\infty(t-T)e^{-(t-T)/\eps}\chi(t)f(t)\,\dt -\int_T^\infty e^{-(t-T)/\eps}\big(2\chi'(t)+(t-T)\chi''(t)\big)m(t)\,\dt\\
&=: I_1(T) + I_2(T)
\end{align*}

\textit{Step 3: conclusion.} Let $k_\eps(\varrho):=\eps^{-2}\varrho\,e^{-\varrho/\eps}$ for $\varrho\geq0$, so that $I_1(T)=-\int_T^\infty k_\eps(t-T)\chi(t)f(t)\,\dt$. As $k_\eps\geq0$ and $\int_0^\infty k_\eps(\varrho)\,{\rm d}\varrho=1$, Young's inequality and Step 1 give $\|I_1\|_{L^2(0,t_0/8)}\leq\|\chi f\|_{L^2(0,\infty)}\leq c\,\|h\|_{H^4(\Omega)}$. On the other hand, $\chi'$ and $\chi''$ vanish outside $[t_0/4,t_0/2]$, and $t_0/8\leq t-T\leq t_0/2$ for $T\in(0,t_0/8)$ and $t\in[t_0/4,t_0/2]$. Hence, by Step 1,
\begin{equation*}
|I_2(T)|\leq c\,e^{-t_0/(8\eps)}\int_{t_0/4}^{t_0/2}|m(t)|\,\dt\leq c\,\eps^{-1/2}e^{-t_0/(8\eps)}\|h\|_{L^2(\Omega)}\qquad\forall T\in(0,t_0/8).
\end{equation*}
As $\sup_{\eps>0}\eps^{-1/2}e^{-t_0/(8\eps)}<\infty$, the assertion follows.
\end{proof}

Note that the proof of Lemma~\ref{lem:local} uses the Euler--Lagrange equation \eqref{55b} only for test functions $\eta\in\Tspace$ which vanish outside $J\times\Omega$ for some compact $J\subset(0,t_0)$.

\subsection{Passage to the limit}\label{passagetothelimit}
Let $\eps_k\to0$ with $\eps_k\in(0,1]$, and let $y^{\eps_k}\in K(y^0,y^1)$ minimize $G_{\eps_k}$. In the following, we pass to not relabeled subsequences without further notice.

\textit{Step 1: compactness.} By \eqref{51b}--\eqref{53b}, the sequence $(y^{\eps_k})_k$ is bounded in $W^{1,\infty}(0,T;L^2(\Omega))\cap L^2(0,T;H^4(\Omega))$ for all $T>0$. Moreover, by \eqref{eq:H3kappa} the sets $\{y^{\eps_k}(t,\cdot)\,:\,k\in\mathbb{N}\}$, $t\in[0,T]$, are bounded in $C^{1,1/2-\kappa}(\Ob)$, hence relatively compact in $C^1(\Ob)$, and by \eqref{eq:timeHoelder} the maps $t\mapsto y^{\eps_k}(t,\cdot)\in C^1(\Ob)$ are equicontinuous on $[0,T]$. By the Ascoli--Arzel\`a Theorem and a diagonal argument we find $y$ such that, for all $T>0$,
\begin{align}
&y^{\eps_k}\overset{*}{\rightharpoonup}y\ \text{ in }W^{1,\infty}(0,T;L^2(\Omega)),\qquad y^{\eps_k}\rightharpoonup y\ \text{ in }L^2(0,T;H^4(\Omega)),\label{conv15}\\
&y^{\eps_k}\to y\ \text{ in }C([0,T];C^1(\Ob)).\label{conv4}
\end{align}
By \eqref{eq:detunif} and \eqref{conv4}, we have $\det\nabla y\geq\hat c(T)$ in $[0,T]\times\Ob$ for all $T>0$. Moreover, ${\rm D}W$ is uniformly continuous on the compact set $\{F\in\Rz^{3\times3}\,:\,|F|\leq\hat c(T)^{-1},\ \det F\geq\hat c(T)\}$, so that \eqref{conv4} and \eqref{eq:detunif} imply
\begin{equation}\label{convDW}
{\rm D}W(\nabla y^{\eps_k})\to{\rm D}W(\nabla y)\quad\text{in}\ C([0,T]\times\Ob)\qquad\forall T>0.
\end{equation}

\textit{Step 2: limit equation.} Let $\varphi\in C^\infty_{\rm c}(\Rz_+\times\Rz^3)$. Lemma~\ref{lem:EL} applies with $\eta:=e^{t/\eps_k}\varphi\in\Tspace$, where we tacitly restrict $\varphi$ to $\Rz_+\times\Ob$. As $e^{-t/\eps}\eps^2\eta_{tt}=\eps^2\varphi_{tt}+2\eps\varphi_t+\varphi$, integrating by parts in time we get
\begin{equation*}
\int_0^\infty\!\!\int_\Omega\Big(-\eps_k^2y^{\eps_k}_t\cdot\varphi_{ttt}-2\eps_ky^{\eps_k}_t\cdot\varphi_{tt}-y^{\eps_k}_t\cdot\varphi_t+{\rm D}W(\nabla y^{\eps_k}):\nabla\varphi+\delta\nabla^4y^{\eps_k}:\nabla^4\varphi\Big)\,\d x\,\dt=0.
\end{equation*}
By \eqref{52b}, the first two terms are of order \UUU $\eps_k^2$ and $\eps_k$, respectively. \EEE Passing to the limit by means of \eqref{conv15} and \eqref{convDW}, we obtain \eqref{eq:eqweak}.

\textit{Step 3: initial conditions.} Condition $y(0,\cdot)=y^0$ follows from \eqref{conv4}, since $y^{\eps_k}(0,\cdot)=y^0$. In order to prove that $y_t(0,\cdot)=y^1$, let $t_0>0$ be arbitrary and let $\tau:=t_0/8$. For $h\in H^4(\Omega)$, Lemma~\ref{lem:local} and \eqref{52b} ensure that the functions $p_k(t):=\int_\Omega y^{\eps_k}_t(t,x)\cdot h(x)\,\d x$ satisfy $\|p_k\|_{H^1(0,\tau)}\leq c\,\|h\|_{H^4(\Omega)}$. As $y^{\eps_k}_t\overset{*}{\rightharpoonup}y_t$ in $L^\infty(0,\tau;L^2(\Omega))$, we have that $p_k\rightharpoonup p_h$ in $H^1(0,\tau)$ where $ p_h =\int_\Omega y_t\cdot h\,\d x$ almost everywhere in $(0,\tau)$, so that $\|p_h\|_{H^1(0,\tau)}\leq c\,\|h\|_{H^4(\Omega)}$. Hence, by the compact embedding $H^1(0,\tau)\subset C([0,\tau])$ and the fact that $p_k(0)=\int_\Omega y^1\cdot h\,\d x$ for all $k$, the continuous representative of $p_h$ (which we still indicate as $p_h$) satisfies
\begin{equation*}
p_h(0)=\int_\Omega y^1\cdot h\,\d x,\qquad|p_h(t)|\leq c\,\|h\|_{H^4(\Omega)},\qquad|p_h(t)-p_h(t')|\leq c\,\|h\|_{H^4(\Omega)}|t-t'|^{1/2}\qquad\forall t,\,t'\in[0,\tau].
\end{equation*}
Let $Y:=(H^4(\Omega))'$. For $t\in[0,\tau]$, let $u(t)\in Y$ be defined by $\langle u(t),h\rangle:=p_h(t)$, which is linear in $h$ at all $t \in [0,\tau]$ owing to the continuity of $p_h$. The above bounds give $u\in C([0,\tau];Y)$ and $u(0)=y^1$. Moreover, for all $h\in H^4(\Omega)$ we have $\langle u(t),h\rangle=\int_\Omega y_t(t,x)\cdot h(x)\,\d x$ for almost every $t\in(0,\tau)$. As $H^4(\Omega)$ is separable, we get $u=y_t$ almost everywhere in $(0,\tau)$ \UUU proving that \EEE $u$ is the continuous representative of $y_t$. Hence, $y_t\in C([0,\tau];Y)$, with $y_t(0,\cdot)=u(0)=y^1$. As $t_0>0$ is arbitrary and continuous representatives of $y_t$ on $[0,\tau]$ and $[0,\tau']$ coincide on $[0,\min\{\tau,\tau'\}]$, we conclude that $y_t\in C([0,\infty);Y)$ with $y_t(0,\cdot)=y^1$.

\textit{Step 4: regularity of the limit.} The fact that $y_t\in L^\infty(\Rz_+;L^2(\Omega))$ follows from \eqref{52b} by lower semicontinuity. Moreover, taking $\eps_k\to0$ in \eqref{51b}, by lower semicontinuity we get
\begin{equation*}
\frac1T\int_t^{t+T}\!\!\int_\Omega|\nabla^4y(r,x)|^2\,\d x\,{\rm d}r\leq\frac{2c}{\delta}\qquad\forall t\geq0,\ T>0.
\end{equation*}
As $t\mapsto\int_\Omega|\nabla^4y(t,x)|^2\,\d x$ is locally integrable, the Lebesgue Differentiation Theorem implies that $\int_\Omega|\nabla^4y(t,x)|^2\,\d x\leq2c/\delta$ for a.e.\ $t\geq0$. Hence, $\nabla^4y\in L^\infty(\Rz_+;L^2(\Omega))$.

This concludes the proof of Theorem~\ref{WEDapproach}.

\section{Constrained trajectories}\label{sec:constraint}

In this section, we show that the WIDE approach is compatible with closed pointwise-in-time constraints. We assume the following.
\begin{itemize}
\item[\textbf{(A2)}] $\Cad\subset C^1(\Ob)$ is closed with respect to the topology of $C^1(\Ob)$ and $y^0\in\inte\Cad$, where $\inte\Cad$ denotes the interior of $\Cad$ in $C^1(\Ob)$.
\end{itemize}
We define
\begin{equation*}
K_\Cad(y^0,y^1):=\{y\in K(y^0,y^1)\,:\,y(t,\cdot)\in\Cad\ \ \forall t\geq0\}
\end{equation*}
and the constrained WIDE functional $G^\Cad_\eps:=G_\eps$ on $K_\Cad(y^0,y^1)$ and $G^\Cad_\eps:=\infty$ else. For $y\in C([0,\infty);C^1(\Ob))$ with $y(0,\cdot)\in\inte\Cad$, in particular for $y\in K_\Cad(y^0,y^1)$, we call
\begin{equation*}
	t^*(y):=\sup\{t>0\,:\,y(s,\cdot)\in\inte\Cad\ \ \forall s\in[0,t]\}
\end{equation*}
the first time at which the constraint becomes active. By continuity, we have $t^*(y)\in(0,\infty]$ and $y(t,\cdot)\in\inte\Cad$ for all $t\in[0,t^*(y))$.

\begin{theorem}[WIDE approach under constraints]\label{thm:constraint}
Assume {\rm (A0)--(A2)}. Then, the following hold.
\begin{enumerate}[label={\rm(\roman*)}]
\item For all $\eps>0$ the functional $G^\Cad_\eps$ admits a global minimizer $y^\eps\in K_\Cad(y^0,y^1)$. If $\eps\in(0,1]$, every minimizer $y^\eps$ of $G^\Cad_\eps$ satisfies $\det\nabla y^\eps>0$ in $[0,\infty)\times\Ob$ and solves the Euler--Lagrange equation \eqref{55b} for all test functions $\eta\in\Tspace$ which vanish outside $J\times\Omega$ for some compact $J\subset(0,t^*(y^\eps))$.
\item Let $\eps_k\to0$ and let $y^{\eps_k}$ be minimizers of $G^\Cad_{\eps_k}$. Then, there exist a not relabeled subsequence and $y$ such that the convergences of Theorem~{\rm\ref{WEDapproach}} hold. The limit $y$ satisfies $y(t,\cdot)\in\Cad$ for all $t\geq0$, $\det\nabla y>0$ in $[0,\infty)\times\Ob$, $y_t,\,\nabla^4y\in L^\infty(\Rz_+;L^2(\Omega))$, the initial conditions $y(0,\cdot)=y^0$ and $y_t(0,\cdot)=y^1$, the latter in the sense that  \UUU $y_t\in C([0,\tau];(H^4(\Omega))')$ for some $\tau>0$, \EEE and solves \eqref{dynamicsHyperelastic} in the distributional sense up to the first time at which the constraint becomes active, namely,
\begin{equation}\label{eq:eqweak-O}
	\int_0^\infty\!\!\int_\Omega\Big(-y_t\cdot\varphi_t+{\rm D}W(\nabla y):\nabla\varphi+\delta\nabla^4y:\nabla^4\varphi\Big)\,\d x\,\dt=0\qquad\forall\varphi\in C^\infty_{\rm c}((0,t^*(y))\times\Rz^3).
\end{equation}
\end{enumerate}
\end{theorem}

The unconstrained case corresponds to the choice $\Cad=C^1(\Ob)$, for which $K_\Cad(y^0,y^1)=K(y^0,y^1)$ and $t^*(y)=\infty$.

\begin{proof}
We follow the proof of Theorem~\ref{WEDapproach} in Section~\ref{section4} and indicate the necessary modifications.

\textit{Step 1: competitor.} By (A2), there exists $\rho_0>0$ such that every $v\in C^1(\Ob)$ with $\|v-y^0\|_{C^1(\Ob)}<\rho_0$ belongs to $\inte\Cad$. In Subsection~\ref{timeScaling}, we additionally choose $\psi$ in such a way that $\|\psi\|_{L^\infty(\Rz_+)}\|y^1\|_{C^1(\Ob)}<\rho_0$. Then, $\overline y(t,\cdot)\in\inte\Cad$ for all $t\geq0$, so that $\overline y\in K_\Cad(y^0,y^1)$ and \eqref{lemma2.2} holds for $G^\Cad_\eps(\overline y)=G_\eps(\overline y)$.

\textit{Step 2: existence.} Let $\eps>0$ and  $(y^k)_k$ be a minimizing sequence for $G^\Cad_\eps$ with $\sup_kG^\Cad_\eps(y^k)\leq G^\Cad_\eps(\overline y)$. Arguing as in Subsection~\ref{timeScaling}, we find $y\in K(y^0,y^1)$ such that, up to a not relabeled subsequence, \eqref{eq:uconv} holds and $G_\eps(y)\leq\liminf_{k\to\infty}G_\eps(y^k)$. As $y^k(t,\cdot)\in\Cad$ for all $t\geq0$ and $\Cad$ is closed in $C^1(\Ob)$, convergence \eqref{eq:uconv} gives $y(t,\cdot)\in\Cad$ for all $t\geq0$. Hence, $y\in K_\Cad(y^0,y^1)$ minimizes $G^\Cad_\eps$.

\textit{Step 3: a priori estimates and positivity of the Jacobian.} Let $\eps\in(0,1]$ and  $y^\eps$ minimize $G^\Cad_\eps$. The rescaled trajectory $w$ of Subsection~\ref{priori} minimizes $\mathcal{J}_\eps$ on the set of time rescalings of trajectories in $K_\Cad(y^0,y^1)$, it has finite energy, and properties (a)--(b) of Subsection~\ref{priori} hold. Indeed, (a) follows from Step 1. As for (b), the inner variations $w\circ\phi$ are admissible \UUU also \EEE in the constrained setting, as their values belong to $\{w(r,\cdot)\,:\,r\geq0\}\subset\Cad$. Hence, estimates \eqref{51b}--\eqref{eq:yttbound} hold for $y^\eps$. As the proof of Lemma~\ref{lem:detunif} only relies on \eqref{51b}--\eqref{eq:yttbound} and on Proposition~\ref{thHealeyKromer}, Lemma~\ref{lem:detunif} holds for minimizers of $G^\Cad_\eps$, as well. In particular, $\det\nabla y^\eps>0$ in $[0,\infty)\times\Ob$.

\textit{Step 4: Euler--Lagrange equation.} Let $\eps\in(0,1]$,  $y$ minimize $G^\Cad_\eps$,  $J\subset(0,t^*(y))$ be compact, and  $\eta\in\Tspace$ vanish outside $J\times\Omega$. Let $b:=\max J$ and  $m_\eta$ and $\sigma_0$ be as in the proof of Lemma~\ref{lem:EL}. As $\eta\in C([0,b];C^1(\Ob))$, we have $\eta(t,\cdot)=0$ for all $t\notin J$. The set $\{y(t,\cdot)\,:\,t\in J\}$ is compact in $C^1(\Ob)$ and contained in the open set $\inte\Cad$. Hence, there exists $\rho>0$ such that every $v\in C^1(\Ob)$ with $\|v-y(t,\cdot)\|_{C^1(\Ob)}<\rho$ for \UUU some \EEE  $t\in J$ belongs to $\inte\Cad$. Possibly reducing $\sigma_0$, we can assume that $\sigma_0m_\eta<\rho$. For $|\sigma|\leq\sigma_0$, we then have $(y+\sigma\eta)(t,\cdot)=y(t,\cdot)\in\Cad$ for $t\notin J$ and $\|(y+\sigma\eta)(t,\cdot)-y(t,\cdot)\|_{C^1(\Ob)}\leq\sigma_0m_\eta<\rho$ for $t\in J$, so that \UUU $(y+\sigma\eta)(t,\cdot)\in\inte\Cad$ for $t\in J$, and also \EEE  $(y+\sigma\eta)(t,\cdot)\in\Cad$ for all $t\geq0$. Hence, $y+\sigma\eta\in K_\Cad(y^0,y^1)$, and the argument of the proof of Lemma~\ref{lem:EL} gives \eqref{55b}. Together with Steps 2--3, this proves (i).

\textit{Step 5: passage to the limit.} Let $\eps_k\to0$ with $\eps_k\in(0,1]$, and let $y^{\eps_k}$ minimize $G^\Cad_{\eps_k}$. By Step 3, Steps 1 and 4 of Subsection~\ref{passagetothelimit} apply with no changes, and give convergences \eqref{conv15}, \eqref{conv4}, and \eqref{convDW}, the bound $\det\nabla y\geq\hat c(T)$ in $[0,T]\times\Ob$ for all $T>0$, and $y_t,\,\nabla^4y\in L^\infty(\Rz_+;L^2(\Omega))$. As $\Cad$ is closed in $C^1(\Ob)$, convergence \eqref{conv4} also gives $y(t,\cdot)\in\Cad$ for all $t\geq0$.

\UUU Let now $b\in(0,t^*(y))$. As $\{y(t,\cdot)\,:\,t\in[0,b]\}$ is compact in $C^1(\Ob)$ and contained in $\inte\Cad$, there exists $\rho>0$ such that every $v\in C^1(\Ob)$ with $\|v-y(t,\cdot)\|_{C^1(\Ob)}<\rho$ for some $t\in[0,b]$ belongs to $\inte\Cad$. By \eqref{conv4}, for $k$ large enough we have $\|y^{\eps_k}(t,\cdot)-y(t,\cdot)\|_{C^1(\Ob)}<\rho$ for all $t\in[0,b]$. \UUU Hence, for all $b\in(0,t^*(y))$ we have $t^*(y^{\eps_k})>b$ for $k$ large enough. Let now $\varphi\in C^\infty_{\rm c}((0,t^*(y))\times\Rz^3)$, and let $J\subset(0,t^*(y))$ be compact and such that $\varphi=0$ outside $J\times\Rz^3$. Choosing $b:=\max J$ above, we get $J\subset(0,t^*(y^{\eps_k}))$ for $k$ large. \EEE By Step 4, equation \eqref{55b} holds for $y^{\eps_k}$ and $\eta:=e^{t/\eps_k}\varphi$, and the argument of Step 2 of Subsection~\ref{passagetothelimit} gives \eqref{eq:eqweak-O}.

\textit{Step 6: local bound.} Let $t_0>0$ and let $y^\eps$ be a minimizer of $G^\Cad_\eps$, $\eps\in(0,1]$, such that $t_0\leq t^*(y^\eps)$. The proof of Lemma~\ref{lem:local} relies on \eqref{51b}--\eqref{eq:yttbound}, on Lemma~\ref{lem:detunif}, and on \eqref{55b} for test functions vanishing outside $J\times\Omega$ for some compact $J\subset(0,t_0)\subset(0,t^*(y^\eps))$. By Steps 3--4, bound \eqref{eq:local} hence holds for $y^\eps$, with the same constant $C$.

\textit{Step 7: initial conditions.} The identification $y(0,\cdot)=y^0$ follows from \eqref{conv4}. Moreover, the constraint is not active close to $t=0$, uniformly in $k$. Indeed, let $t_0\in(0,t^*(y))$, which is possible as $t^*(y)>0$. \UUU By Step 5, \EEE we have $t^*(y^{\eps_k})>t_0$ for $k$ large. By Step 6, bound \eqref{eq:local} holds for $y^{\eps_k}$ for $k$ large, and the argument of Step 3 of Subsection~\ref{passagetothelimit} for this fixed $t_0$ gives \UUU $y_t\in C([0,t_0/8];(H^4(\Omega))')$ with $y_t(0,\cdot)=y^1$, \UUU proving \EEE (ii).
\end{proof}

\section{\UUU Homeomorphic deformations}\label{sec:CN}
	
	In this section, we apply Theorem~\ref{thm:constraint} to the \UUU case of homeomorphic deformations. 
    The positivity of the Jacobian ensures that deformations are locally injective, but does not \UUU imply global injectivity. In its strongest form, injectivity excludes self-contact at the boundary, as well, namely, \EEE 
    $y(t,\cdot)\in\UUU \mathcal{O}_{\rm inj} \EEE$ for all $t\geq0$, where
	\begin{equation*}
		\UUU \mathcal{O}_{\rm inj} \EEE:=\{v\in C^1(\Ob)\,:\,v\ \text{is injective on}\ \Ob\ \text{and}\ \det\nabla v>0\ \text{on}\ \Ob\}.
	\end{equation*}
	The set $\UUU \mathcal{O}_{\rm inj} \EEE$ is open in $C^1(\Ob)$, see Lemma~\ref{lem:stability} below, but not closed. Hence, it does not satisfy (A2), and the existence argument of Theorem~\ref{thm:constraint} does not \UUU directly \EEE apply, as limits of minimizing sequences may leave $\UUU \mathcal{O}_{\rm inj}$ \UUU (think of a sequence of injective deformations on $\Ob$ whose $C^1$ limit shows self-contact at the boundary).  \EEE We hence consider closed sets $\Cad$ containing $\UUU \mathcal{O}_{\rm inj} \EEE$. A natural choice is given by the Ciarlet--Ne\v{c}as inequality \cite{CiarletNecas87}, namely, by the set
	\begin{equation*}
		\CN:=\Big\{v\in C^1(\Ob)\,:\,\int_\Omega\det\nabla v\,\d x\leq|v(\Omega)|\Big\},
	\end{equation*}
	where $|\cdot|$ denotes the Lebesgue measure in $\Rz^3$. For $v\in C^1(\Ob)$, the set $v(\Omega)$ is $\sigma$-compact, hence measurable. Moreover, $|v(\partial\Omega)|=0$, as $v$ \UUU fulfills the Lusin $(N)$ property \cite[Thm.~4.2, p.~63]{Hencl-Koskela}. \EEE   In particular, $|v(\Ob)|=|v(\Omega)|$. We check below that $\CN$ is closed and contains $\UUU \mathcal{O}_{\rm inj} \EEE$, see Lemmas~\ref{lem:CNclosed} and~\ref{lem:CNinj}.

\begin{corollary}[Homeomorphic deformations]\label{cor:CN}
	Assume {\rm (A0)--(A1)}, let $y^0$ be injective on $\Ob$, and let $\Cad\subset C^1(\Ob)$ be closed with $\UUU \mathcal{O}_{\rm inj} \EEE\subset\Cad\subset\CN$, for instance $\Cad=\CN$ or $\Cad=\overline{\mathcal{H}}_{\rm inj}$, the closure of $\UUU \mathcal{O}_{\rm inj} \EEE$ in $C^1(\Ob)$. Then, {\rm (A2)} holds and the assertions of Theorem~{\rm\ref{thm:constraint}} hold. Moreover, for all $t\geq0$ the maps $y(t,\cdot)$ and, for $\eps\in(0,1]$, $y^\eps(t,\cdot)$ are injective in $\Omega$, \UUU hence are \EEE homeomorphisms of $\Omega$ onto the open sets $y(t,\Omega)$ and $y^\eps(t,\Omega)$, respectively. Eventually, the first time of self-contact
	\begin{equation*}
		t_{\rm c}:=\sup\{t>0\,:\,y(s,\cdot)\ \text{is injective on}\ \Ob\ \ \forall s\in[0,t]\}
	\end{equation*}
	satisfies $t_{\rm c}= t^*(y)$. In particular, $y$ solves \eqref{dynamicsHyperelastic}--\eqref{dynamicsHyperelastic2} up to the first time of self-contact.
\end{corollary}

In the remainder of this section, we prove Corollary~\ref{cor:CN}. We start by showing that $\UUU \mathcal{O}_{\rm inj} \EEE$ is open.

\begin{lemma}[Stability of injectivity]\label{lem:stability}
	The set $\UUU \mathcal{O}_{\rm inj} \EEE$ is open in $C^1(\Ob)$.
\end{lemma}

\begin{proof}
 Let $\mathcal{E}$ be a bounded linear extension operator from $C^1(\Ob)$ to $C^1(\Rz^3)$, which exists as $\partial\Omega$ is of class $C^1$. For instance, the operator constructed in \cite[Section 5.4]{evans} by local flattening of the boundary and higher-order reflection has this property.
 
	Let $v\in\UUU \mathcal{O}_{\rm inj} \EEE$ and assume by contradiction that there exist $w_k\in C^1(\Ob)\setminus\UUU \mathcal{O}_{\rm inj} \EEE$ with $w_k\to v$ in $C^1(\Ob)$. Then, for all $k$, either (a) $\det\nabla w_k(x_k)\leq0$ for some $x_k\in\Ob$, or (b) $w_k(x_k)=w_k(x_k')$ for some $x_k,\,x_k'\in\Ob$ with $x_k\neq x_k'$. Up to subsequences, $x_k\to x$ and $x_k'\to x'$, and $\mathcal{E}w_k\to \mathcal{E}v$ in $C^1(\Rz^3)$. If (a) holds for infinitely many $k$, we get $\det\nabla v(x)\leq0$, a contradiction. If (b) holds for infinitely many $k$, we get $v(x)=v(x')$, hence $x=x'$ by injectivity. Let $A:=\nabla v(x)=\nabla(\mathcal{E}v)(x)$, which is invertible, and let $r>0$ be such that $|\nabla(\mathcal{E}v)(z)-A|\leq1/(4|A^{-1}|)$ for $|z-x|\leq r$. For $k$ large, we have $x_k,\,x_k'\in B_r(x)$ and $\|\nabla(\mathcal{E}w_k)-\nabla(\mathcal{E}v)\|_{C(\Rz^3)}\leq1/(4|A^{-1}|)$. As $\mathcal{E}w_k=w_k$ on $\Ob$ and $B_r(x)$ is convex, we get
	\begin{equation*}
		\begin{aligned}
			0=|w_k(x_k)-w_k(x_k')|&=\left|\int_0^1\nabla(\mathcal{E}w_k)\big(x_k'+\tau(x_k-x_k')\big)(x_k-x_k')\,{\rm d}\tau\right|\\
			&\geq|A(x_k-x_k')|-\frac{|x_k-x_k'|}{2|A^{-1}|}\geq\frac{|x_k-x_k'|}{2|A^{-1}|}>0,
		\end{aligned}
	\end{equation*}
	a contradiction.   
\end{proof}

We now check that the Ciarlet--Ne\v{c}as inequality defines a closed set and characterize it for maps with positive Jacobian. \UUU This is the content of the following two lemmas. \EEE

\begin{lemma}[Closedness]\label{lem:CNclosed}
	The set $\CN$ is closed in $C^1(\Ob)$.
\end{lemma}

\begin{proof}
	Let $v_k\in\CN$ with $v_k\to v$ in $C^1(\Ob)$, and let $\mu>0$. By the outer regularity of the Lebesgue measure, there exists an open set $O_\mu\subset\Rz^3$ with $v(\Ob)\subset O_\mu$ and $|O_\mu\setminus v(\Ob)|<\mu$. As $v(\Ob)$ is compact, we have $d_\mu:={\rm dist}(v(\Ob),\Rz^3\setminus O_\mu)>0$. For $k$ large enough, $\|v_k-v\|_{C(\Ob)}<d_\mu$, so that $v_k(\Omega)\subset O_\mu$ and
	\begin{equation*}
		\int_\Omega\det\nabla v_k\,\d x\leq|v_k(\Omega)|\leq|O_\mu|=|O_\mu\setminus v(\Ob)|+|v(\Ob)|<\mu+|v(\Omega)|,
	\end{equation*}
	where we used that $|v(\Ob)|=|v(\Omega)|$. As $\nabla v_k\to\nabla v$ uniformly in $\Ob$, letting $k\to\infty$ we get $\int_\Omega\det\nabla v\,\d x\leq\mu+|v(\Omega)|$. As $\mu>0$ is arbitrary, we conclude that $v\in\CN$.
\end{proof}

\begin{lemma}[Injectivity]\label{lem:CNinj}
	Let $v\in C^1(\Ob)$ with $\det\nabla v>0$ on $\Ob$. Then, $v\in\CN$ if and only if $v$ is injective in $\Omega$. In this case, $v(\Omega)$ is open and $v$ is a homeomorphism of $\Omega$ onto $v(\Omega)$.
\end{lemma}

\begin{proof}
	By the area formula \cite[Theorem 3.9]{EvansGariepy}, we have
	\begin{equation*}
		\int_\Omega\det\nabla v\,\d x=\int_{\Rz^3}N(z)\,{\rm d}z,\qquad N(z):=\#\{x\in\Omega\,:\,v(x)=z\}.
	\end{equation*}
	As $N\geq1$ on $v(\Omega)$ and $N=0$ elsewhere, we have $\int_\Omega\det\nabla v\,\d x\geq|v(\Omega)|$, with equality if and only if $N=1$ almost everywhere in $v(\Omega)$. If $v$ is injective in $\Omega$, then $N=1$ on $v(\Omega)$ and $v\in\CN$. Conversely, let $v\in\CN$, so that $N=1$ almost everywhere in $v(\Omega)$, and assume by contradiction that $v(x_1)=v(x_2)=:z$ for some $x_1\neq x_2$ in $\Omega$. By the inverse function theorem, there exist disjoint open neighborhoods $U_i\subset\Omega$ of $x_i$ such that $v(U_i)$ is an open neighborhood of $z$, $i=1,2$. Hence, $N\geq2$ on the nonempty open set $v(U_1)\cap v(U_2)$, which has positive measure, a contradiction. Eventually, by the inverse function theorem $v$ is an open map on $\Omega$. Hence, if $v$ is injective in $\Omega$, then $v(\Omega)$ is open and $v$ is a homeomorphism of $\Omega$ onto $v(\Omega)$.
\end{proof}

\UUU \begin{lemma}[Self-contact]\label{lem:selfcontact}
	Let $v\in\inte\CN$ with $\det\nabla v>0$ on $\Ob$. Then, $v\in\UUU \mathcal{O}_{\rm inj} \EEE$.
\end{lemma}

\begin{proof}
	Assume by contradiction that $v(x_1)=v(x_2)=:z$ for some $x_1\neq x_2$ in $\Ob$. By Lemma~\ref{lem:CNinj},  $x_1, x_2\in\partial\Omega$.

	Let $U_1,\,U_2\subset\Rz^3$ be disjoint open balls centered at $x_1$ and $x_2$, respectively, and let $\varphi\in C^\infty_{\rm c}(U_1)$ with $\varphi=1$ in a neighborhood $V_1$ of $x_1$. The set $O_2:=v(U_2\cap\Omega)$ is open and $z$ belongs to its closure. For $p\in O_2$, let $w_p:=v+\varphi\,(p-z)$. Then, $\|w_p-v\|_{C^1(\Ob)}\leq\|\varphi\|_{C^1(\Rz^3)}|p-z|$, so that $w_p\to v$ in $C^1(\Ob)$ as $p\to z$, and $\det\nabla w_p>0$ on $\Ob$ for $p\in O_2$ close to $z$. Moreover, $w_p=v$ on $U_2\cap\Omega$, so that $w_p(U_2\cap\Omega)=O_2$. On the other hand, $w_p(x)=v(x)+p-z\to p$ as $x\to x_1$ with $x\in V_1\cap\Omega$, and $O_2$ is an open neighborhood of $p$. Hence, there exist $x\in V_1\cap\Omega$ and $x'\in U_2\cap\Omega$ with $w_p(x)=w_p(x')$, and $x\neq x'$ as $U_1\cap U_2=\emptyset$. Thus, $w_p$ is not injective in $\Omega$, so that $w_p\notin\CN$ by Lemma~\ref{lem:CNinj}. We have that $w_p\to v$ in $C^1(\Ob)$ as $p\to z$, which contradicts $v\in\inte\CN$.
\end{proof}
\EEE

\begin{proof}[Proof of Corollary~{\rm\ref{cor:CN}}]
	By Lemmas~\ref{lem:CNclosed} and \ref{lem:CNinj}, $\CN$ is closed in $C^1(\Ob)$ and $\UUU \mathcal{O}_{\rm inj} \EEE\subset\CN$. Hence, $\overline{\mathcal{H}}_{\rm inj}\subset\CN$, so that $\Cad=\overline{\mathcal{H}}_{\rm inj}$ and $\Cad=\CN$ are admissible choices. Let now $\Cad$ be as in the statement. As $\UUU \mathcal{O}_{\rm inj} \EEE$ is open by Lemma~\ref{lem:stability} and $\UUU \mathcal{O}_{\rm inj} \EEE\subset\Cad$, we get
	\begin{equation}\label{eq:intCN}
		\UUU \mathcal{O}_{\rm inj} \EEE\subset\inte\Cad.
	\end{equation}
	In particular, $y^0\in\UUU \mathcal{O}_{\rm inj} \EEE\subset\inte\Cad$ by (A0) and the injectivity of $y^0$ on $\Ob$, so that (A2) holds and Theorem~\ref{thm:constraint} applies. By Theorem~\ref{thm:constraint}.(i)--(ii), the maps $y(t,\cdot)$ and, for $\eps\in(0,1]$, $y^\eps(t,\cdot)$ belong to $\Cad\subset\CN$ and have positive Jacobian on $\Ob$ for all $t\geq0$. By Lemma~\ref{lem:CNinj}, they are injective in $\Omega$ and homeomorphisms of $\Omega$ onto their images. Eventually, if $y(s,\cdot)$ is injective on $\Ob$ for all $s\in[0,t]$, then $y(s,\cdot)\in\UUU \mathcal{O}_{\rm inj} \EEE\subset\inte\Cad$ for all $s\in[0,t]$ by \eqref{eq:intCN}, as $\det\nabla y>0$ in $[0,\infty)\times\Ob$. Hence, $t_{\rm c}\leq t^*(y)$. \UUU Conversely, for all $s\in[0,t^*(y))$ we have $y(s,\cdot)\in\inte\Cad\subset\inte\CN$ and $\det\nabla y(s,\cdot)>0$ on $\Ob$, so that $y(s,\cdot)\in\UUU \mathcal{O}_{\rm inj} \EEE$ by Lemma~\ref{lem:selfcontact}. Hence, $t_{\rm c}=t^*(y)$, \EEE and $y$ solves \eqref{dynamicsHyperelastic}--\eqref{dynamicsHyperelastic2} on $(0,t_{\rm c})$ by Theorem~\ref{thm:constraint}.(ii). Moreover, $t_{\rm c}>0$, as $y(0,\cdot)=y^0\in\UUU \mathcal{O}_{\rm inj} \EEE$, the set $\UUU \mathcal{O}_{\rm inj} \EEE$ is open, and $t\mapsto y(t,\cdot)\in C^1(\Ob)$ is continuous.
\end{proof}

\begin{remark}[Self-contact]\label{rem:homeo}
	If a minimizer $y^\eps$ of $G^\Cad_\eps$, with $\Cad$ as in Corollary~\ref{cor:CN}, satisfies $y^\eps(t,\cdot)\in\UUU \mathcal{O}_{\rm inj} \EEE$ for all $t\geq0$, then it minimizes $G_\eps$ among all trajectories in $K(y^0,y^1)$ with values in $\UUU \mathcal{O}_{\rm inj} \EEE$. At times at which the constraint is active, that is, in case of self-contact, variations of the form $y^\eps+\sigma\eta$ may violate the constraint for $\sigma>0$ or $\sigma<0$, and the Euler--Lagrange equation \eqref{55b} is expected to include contact forces, see \cite{PalmerHealey17} for the static case and \cite{CesikGravinaKampschulte24} for a dynamic setting.
\end{remark}

\subsection*{Acknowledgement} The authors acknowledge (partial) financial support from the Austrian Science Fund (FWF) grants \UUU 10.55776/PAT1408325 and 10.55776/PIN4265025  and from the \EEE CSF grant 23-04766S.

\UUU
\subsection*{AI use declaration} A large language model (Opus 5.5, December 2026) has been used for proofreading and suggesting some mathematical argument, specifically in connection with Lemmas 4.2 and 4.3, Step 3 of Section 4.6, and Sections 5 and 6.
All arguments have been independently verified. The authors take full responsibility for the manuscript.
\EEE

\end{document}